\documentclass[oneside,a4paper]{amsart}

\usepackage[T1]{fontenc}
\usepackage[utf8]{inputenc}
\usepackage{lmodern}
\usepackage{amsmath, amsthm, amsfonts, amssymb}

\usepackage[dvipsnames]{xcolor} 
\usepackage{url}
\usepackage{nicefrac}
\usepackage[all]{xy}
\usepackage{placeins} 

\usepackage{euscript} 
\usepackage{enumitem} 

\usepackage{hyperref}
\hypersetup{
    pdftitle={The Elementary Type Conjecture is true},
    pdfauthor={Piotr Pstr\k{a}gowski},
    colorlinks, linkcolor=NavyBlue,
    citecolor=OliveGreen, urlcolor=RedOrange
}
\usepackage[nameinlink,capitalise,noabbrev]{cleveref} 
\usepackage{todonotes}
\setuptodonotes{fancyline, color=green!30}

\usepackage{tikz-cd}
\usepackage{tikz}
\usetikzlibrary{arrows,backgrounds,
    decorations.pathreplacing,
    decorations.pathmorphing
}
\usetikzlibrary{matrix,arrows}
\usepackage{colonequals}

\newcommand{\Gal}{\mathrm{Gal}} 

\newcommand{\F}{\mathbf{F}} 

\newcommand{\fieldl}{\mathbf{F}_{\ell}} 

\newcommand{\nocontentsline}[3]{}
\newcommand{\tocless}[2]{\bgroup\let\addcontentsline=\nocontentsline#1{#2}\egroup}

\newcommand{\Hrm}{\mathrm{H}}

\newcommand{\ZZ}{\mathbf{Z}}
\newcommand{\QQ}{\mathbf{Q}}

\newcommand{\mfrak}{\mathfrak{m}}

\theoremstyle{plain}

\newtheorem{theorem}{Theorem}[section]
\newtheorem{lemma}[theorem]{Lemma}
\newtheorem{proposition}[theorem]{Proposition}
\newtheorem{corollary}[theorem]{Corollary}

\theoremstyle{definition}
\newtheorem{example}[theorem]{Example}

\newtheorem{recollection}[theorem]{Recollection}
\crefname{recollection}{Recollection}{Recollection}
\Crefname{recollection}{Recollection}{Recollection}
\newtheorem{definition}[theorem]{Definition}

\newtheorem{notation}[theorem]{Notation}
\crefname{notation}{Notation}{Notations}
\Crefname{notation}{Notation}{Notations}

\newtheorem*{remark*}{Remark}
\newtheorem*{terminology*}{Terminology}
\newtheorem*{interpretation*}{Interpretation}
\newtheorem*{definition*}{Definition}
\newtheorem*{conjecture*}{Conjecture}
\newtheorem*{notation*}{Notation}
\newtheorem*{convention*}{Convention}

\theoremstyle{remark}

\numberwithin{equation}{section}

\makeatletter
  \def\subsection{\@startsection{subsection}{1}%
  \z@{.7\linespacing\@plus\linespacing}{.5\linespacing}%
  {\normalfont\bfseries\centering}}
\makeatother

\let\oldtocsection=\tocsection
\let\oldtocsubsection=\tocsubsection
\let\oldtocsubsubsection=\tocsubsubsection
\renewcommand{\tocsection}[2]{\hspace{0em}\oldtocsection{#1}{#2}}
\renewcommand{\tocsubsection}[2]{\hspace{1em}\oldtocsubsection{#1}{#2}}
\renewcommand{\tocsubsubsection}[2]{\hspace{2em}\oldtocsubsubsection{#1}{#2}}

\calclayout

\newcommand{\Ocal}{\mathcal{O}}

\DeclareMathOperator{\im}{im}

\DeclareMathOperator{\K}{K}

\DeclareMathOperator{\res}{res}

\mathchardef\mhyphen="2D
\begin{document}

\title[The Elementary Type Conjecture is true]{The Elementary Type Conjecture is true}

\author{Piotr Pstr\k{a}gowski}
\address{Department of Mathematics, University of Washington, Seattle WA}
\email{pstragowski.piotr@gmail.com}

\begin{abstract}
We prove Efrat's Elementary Type Conjecture for finitely generated maximal pro-$\ell$ quotients of absolute Galois groups of fields containing a primitive $\ell$-th root of unity. We show that every such group is a free product of subgroups of particularly simple form and consequently admits an inductive construction from cyclic groups and Demu\v{s}kin groups of $\ell$-adic type. By the work of Min{\'a}{\v c}, Palaisti, Pasini, T{\^a}n and Quadrelli, this implies that mod $\ell$ Galois cohomology of such fields with finitely many $\ell$-power classes is universally Koszul and satisfies the strong Massey product vanishing property.
\end{abstract}

\maketitle
\setcounter{tocdepth}{2}
\tableofcontents

\section{Introduction} 

A classical Galois realization problem asks which profinite groups can be realized as the absolute Galois group $G_{K} \colonequals \Gal(K^{\mathrm{sep}}/K)$ of a field $K$ \cite{artin1927kennzeichnung,lubotzky1981subgroups,efrat2011descending}.

If $\ell$ is a prime different from $\mathrm{char}(K)$ and $\zeta_{\ell} \in K$, where $\zeta_\ell$ is a primitive $\ell$-th root of unity, the celebrated norm residue theorem of Voevodsky and Rost gives an isomorphism
\[
\K^{M}_{\ast}(K)/\ell \xrightarrow{\simeq} \Hrm^{\ast}(G_{K}, \fieldl)
\]
between the mod $\ell$ Milnor $K$-theory and the cohomology of the Galois group \cite{rost2002norm,voevodsky2003motivic,voevodsky2011motivic}. This imposes strong restrictions on the absolute Galois groups of such fields, as their cohomology must be a quadratic algebra. Since every closed subgroup is itself the absolute Galois group of a field in the same class, this property must be shared by all closed subgroups.

One consequence of the norm residue isomorphism is that the canonical surjection $G_{K} \rightarrow G_{K}(\ell)$ from the absolute Galois group onto its maximal pro-$\ell$ quotient induces an isomorphism 
\[
\Hrm^{\ast}(G_{K}(\ell), \fieldl) \rightarrow \Hrm^{\ast}(G_{K}, \fieldl)
\]
on cohomology. Thus, for many purposes, one can replace $G_{K}$ by $G_{K}(\ell)$, which as a pro-$\ell$ group has a much more regular structure, and is more tightly controlled by its cohomology ring. This group can itself be identified with the Galois group $\Gal(K(\ell)/K)$ of the maximal pro-$\ell$ Galois extension $K \subseteq K(\ell)$. 

A variant on the Galois realization problem asks for the structure of $G_{K}(\ell)$ as a pro-$\ell$ group. In many cases, it can be described very explicitly, for example: 
\begin{enumerate}
    \item if $K$ is a finite field, $G_{K}(\ell) \simeq \ZZ_{\ell}$ is the infinite procyclic group, 
    \item if $K$ is a real closed field, then $G_{K}(2) \simeq C_{2}$ is the group of order two, 
    \item if $K / \QQ_{\ell}(\zeta_{\ell})$ is a local $\ell$-adic field, then $G_{K}(\ell)$ is an infinite Demu\v{s}kin group; that is, a Poincar\'e duality pro-$\ell$-group of dimension two. 
\end{enumerate}

The \emph{Elementary Type Conjecture} of Efrat predicts that for any field $K$ containing $\zeta_{\ell}$, if $G_{K}(\ell)$ is finitely generated, then in a precise sense it can be built in finitely many steps using only the three pieces above \cite{jacob1989recursive, efrat1995orderings,efrat1997pro,efrat1998small, efrat2024symbol}. This is a deep conjecture with wide consequences for the structure of $G_{K}(\ell)$ and the absolute Galois group itself, some of which we discuss below. For a historical perspective, we refer the reader to \cite[{\S 1.2}]{efrat2025elementary}. 

\subsection{Statement of results} 

In this paper, we prove the arithmetic form of the Elementary Type Conjecture: 

\begin{theorem}[{The arithmetic Elementary Type Conjecture, \cref{theorem:end_of_paper_elementary_type_conjecture_arithmetic_form}}]
\label{theorem:introduction_elementary_type_conjecture_arithmetic_form}
Suppose that $G_{K}(\ell)$ is finitely generated. Then there is a finite collection of subgroups $G_{1}, \ldots, G_{n} \subseteq G_{K}(\ell)$ such that the induced map 
\[
G_{1} \ast \ldots \ast G_{n} \rightarrow G_{K}(\ell) 
\]
from the free pro-$\ell$ product is an isomorphism and for each $1 \leq i \leq n$, one of the following holds:  
\begin{enumerate}
    \item $G_{i} \simeq \ZZ_{\ell}$; that is, $G_{i}$ is isomorphic to the $\ell$-adics, 
    \item $G_{i} \simeq C_{2}$; that is, $G_{i}$ is isomorphic to the cyclic group of order two,
    \item $G_{i} = D_{u}$ is a decomposition group of a valuation $u$ which extends to $K(\ell)$ with a non-trivial inertia subgroup. 
\end{enumerate}
\end{theorem}
We note that the above result does not a priori make any mention of Demu\v{s}kin groups, or of an inductive construction, but instead it posits that $G_{K}(\ell)$ can always be decomposed into factors which are either cyclic or have interesting arithmetic behind them in the form of a valuation. 

Efrat showed that \cref{theorem:introduction_elementary_type_conjecture_arithmetic_form} implies an inductive, ``LEGO''-style decomposition of groups $G_{K}(\ell)$  \cite[{Theorem 8.3, Theorem 12.5}]{efrat2025elementary}, as well as a strong restriction on which Demu\v{s}kin groups can arise in this way and from which fields. To describe these consequences, we will need to introduce a bit more terminology. 

Since we assume that $K$ contains the primitive $\ell$-th root of unity, the cyclotomic character $G_{K} \rightarrow \ZZ_{\ell}^{\times}$ encoding the action on $\ell$-power roots of unity in the separable closure factors through the subgroup $\ZZ_{\ell}^{\times, 1} \colonequals 1 + \ell \ZZ_{\ell} \subseteq \ZZ_{\ell}^{\times}$ of principal units. This subgroup is pro-$\ell$, thus the cyclotomic character factors uniquely through a homomorphism $\theta_{K} \colon G_{K}(\ell) \rightarrow \ZZ_{\ell}^{\times, 1}$. 

The ``LEGO'' form of the Elementary Type Conjecture provides a description of $(G_{K}(\ell), \theta_{K})$ as a \emph{cyclotomic pro-$\ell$ pair}; that is, as a pro-$\ell$ group equipped with a continuous homomorphism into $\ZZ_{\ell}^{\times, 1}$. 

\begin{definition}
We define the subcategory $\mathrm{ET}_{\ell} \subseteq \mathrm{ProGrp}_{/\ZZ_{\ell}^{\times, 1}}$ of cyclotomic pro-$\ell$-pairs of \emph{elementary type} as the smallest subcategory containing: 
\begin{enumerate}
\item the \emph{trivial pair} $(1, 1)$ of the trivial group and the unique group homomorphism $1 \hookrightarrow \ZZ_{\ell}^{\times, 1}$, 
\item for every $\alpha \in \ZZ_{\ell}^{\times, 1}$, the pair $(\ZZ_{\ell}, \alpha^{-})$ consisting of the 
\emph{infinite cyclic} pro-$\ell$ group and the unique homomorphism $\alpha^{-} \colon \ZZ_{\ell} \rightarrow \ZZ_{\ell}^{\times, 1}$ satisfying $1 \mapsto \alpha$, 
\item when $\ell = 2$, the pair $(C_{2}, \theta)$ consisting of the \emph{cyclic group of order two} and the unique nontrivial homomorphism $\theta \colon C_{2} \rightarrow \{ 1, -1 \} \subseteq \ZZ_{2}^{\times, 1}$, 
\item cyclotomic pairs $(G, \theta)$ of \emph{$\ell$-adic type}, i.e. those isomorphic to $(G_{K}(\ell), \theta_{K})$ for a finite extension $K / \QQ_{\ell}(\zeta_{\ell})$, 
\end{enumerate}
and closed under the following two operations:
\begin{enumerate}
\item if $(G_{1}, \theta_{1}), (G_{2}, \theta_{2})$ are of elementary type, then so is their \emph{free pro-$\ell$ product} $G = G_{1} \ast G_{2}$ together with the unique map $\theta \colon G \rightarrow \ZZ_{\ell}^{\times, 1}$ which restricts to $\theta_{i}$ on each factor,
\item if $(G, \theta)$ is of elementary type, then so is the \emph{semi-direct product} $G' \colonequals \ZZ_{\ell} \rtimes G$, where $G$ acts on $\ZZ_{\ell}$ by $\theta$, with $\theta'$ given by the composite $\ZZ_{\ell} \rtimes G \rightarrow G \rightarrow \ZZ_{\ell}^{\times, 1}$ 
\end{enumerate}
\end{definition}

We note that cyclotomic pairs $(G, \theta)$ of $\ell$-adic type can be described very explicitly. For such pairs, $G$ is an infinite Demu\v{s}kin group, belonging to the classical family of Poincar\'e duality pro-$\ell$ groups of dimension two studied by Demu\v{s}kin, Serre and Labute \cite{demushkin1961group,serre1964structure,labute1967classification}, and $\theta$ can be identified with the action on the dualizing module and hence can be recovered directly from $G$. 

\begin{theorem}[{Efrat's Elementary Type Conjecture, ``LEGO'' form}]
\label{theorem:introduction_lego_form_of_the_elementary_type_conjecture}
Suppose that $G_{K}(\ell)$ is finitely generated. Then $(G_{K}(\ell), \theta_{K})$ is of elementary type. 
\end{theorem}

The arithmetic form of the Elementary Type Conjecture has particularly strong consequences for fields whose maximal pro-$\ell$ Galois group is a Demu\v{s}kin group of rank at least three. Indeed, any such field must be close to an $\ell$-adic local field in the following sense.

\begin{theorem}
\label{theorem:introduction_demushkin_fields_are_arithmetically_demushkin}
Suppose that $G_{K}(\ell)$ is a finitely generated Demu\v{s}kin group of rank at least three. Then $K$ is \emph{arithmetically Demu\v{s}kin} in the sense of \cite[{Definition 12.1}]{efrat2025elementary}. In particular, $(G_{K}(\ell), \theta_{K})$ is of $\ell$-adic type. 
\end{theorem}

The definition of an arithmetically Demu\v{s}kin field is a bit involved, and we refer the reader to \cite{efrat2025elementary} for the details, but it implies, in particular, that $K$ admits an $\ell$-henselian valuation with value group satisfying $\ell \Gamma_{K} = \Gamma_{K}$ such that the residue field is, up to completion, a finite extension of $\QQ_{\ell}(\zeta_{\ell})$. In this sense, \cref{theorem:introduction_demushkin_fields_are_arithmetically_demushkin} informally implies that any field $K$ for which $G_{K}(\ell)$ is a finitely generated Demu\v{s}kin group of rank at least three is ``close to an $\ell$-adic local field''. 

We note that being of $\ell$-adic type is a strong condition on a Demu\v{s}kin group. In particular, it implies $\mathrm{rk}(G) \geq 3$, $\mathrm{index} \colonequals [ \ZZ_{\ell}^{\times, 1} : \mathrm{im}(\theta)] < \infty$, and the divisibility relation\footnote{To see this, we note that if $K / \QQ_{\ell}(\zeta_{\ell})$ is a finite extension, then $\mathrm{rk}(G_{K}(\ell)) = [K : \QQ_{\ell}]+2$ and $\mathrm{im}(\theta) = \mathrm{Gal}(\QQ_{\ell}(\zeta_{\ell^{\infty}}) / (\QQ_{\ell}(\zeta_{\ell^{\infty}}) \cap K))$.} 
\[
\mathrm{index} \mid (\mathrm{rk}(G)-2).
\]
The last condition is very strong. For example, when $\ell = 2$ and $\mathrm{rk}(G) = 3$, it implies that $\im(\theta_{K}) = \ZZ_{\ell}^{\times, 1}$ and thus that $G_{K}(2) \simeq G_{\QQ_{2}}(2)$, recovering a recent deep result of Min\'a\v{c}--T\^an--Th\d{o} \cite{minac2026classification}. 

To illustrate the strength of the Elementary Type Conjecture, we note that the literature contains a variety of results proven for pro-$\ell$ groups of elementary type. For example, if $(G, \theta)$ is of elementary type, then it is known that: 
\begin{enumerate}
    \item $\Hrm^{\ast}(G, \fieldl)$ is a \emph{Poincar\'e-Birkhoff-Witt} algebra, as proven by Min{\'a}{\v c}--Pasini--Quadrelli--T{\^a}n \cite[Theorem~A]{minac2021koszul}.  In particular, since such algebras are Koszul \cite{polishchuk2005quadratic}, $\Hrm^{\ast}(G, \fieldl)$ satisfies the Koszulity conjecture of Positselski \cite{positselski1995koszul, positselski2014galois}. 
    \item $\Hrm^{\ast}(G, \fieldl)$ is \emph{universally Koszul}; that is, every ideal generated in degree one is a Koszul ideal. This is a result of Min{\'a}{\v c}--Palaisti--Pasini--T{\^a}n \cite[Theorems~A--C]{minac2020enhanced}. 
    \item $\Hrm^{\ast}(G, \fieldl)$ satisfies the \emph{strong Massey vanishing property}; that is, for every $n \geq 3$ and every collection $a_1,\ldots,a_n\in \Hrm^1(G, \fieldl)$ satisfying $a_i\cup a_{i+1} = 0$, the Massey product
\[
\langle a_1, \ldots, a_n \rangle
\]
is defined and contains zero. This is the work of Quadrelli \cite[Theorem~1.2]{quadrelli2024massey}, \cite[Theorem~1.3]{quadrelli2024masseyb}. 
    \item if $\ell$ is odd or $\mathrm{im}(\theta) \subseteq 1 + 4\ZZ_2$, then $(G, \theta)$ has the \emph{Bogomolov-Positselski property}; that is, the $\theta$-commutator subgroup 
\[
K_\theta(G) \colonequals 
\overline{\left\langle
h^{-\theta(g)}ghg^{-1}
\ \middle|\
g\in G,\ h\in\ker\theta
\right\rangle}
\]
is a free pro-$\ell$ group. In particular, if $\theta$ is trivial, then $\overline{[G, G]}$ is free pro-$\ell$. This is a result of Quadrelli--Weigel \cite[Theorem~1.2]{quadrelli2022oriented}. 
\end{enumerate}

\cref{theorem:introduction_lego_form_of_the_elementary_type_conjecture} shows that all of these properties in fact hold for all finitely generated groups of the form $G_{K}(\ell)$ (in the Bogomolov-Positselski case at $\ell = 2$, under the additional assumption that $\sqrt{-1} \in K$). Note that since $\Hrm^{\ast}(G_{K}, \fieldl) \simeq \Hrm^{\ast}(G_{K}(\ell), \fieldl)$, the first three properties are really properties of the Galois cohomology algebra in the usual sense. For further results on pro-$\ell$ groups of elementary type, see
\cite{quadrelli2016one,minac2021mild,efrat2024symbol,efrat2025elementary,feuerpfeil2027bogomolov,blumer2026cohomological,dario2020free,pal2026completed}.

We remark here that it was the Koszulity consequence for $\Hrm^{\ast}(G_{K}, \fieldl)$ that first got the author interested in this problem. It turns out that this property of Galois cohomology is closely related to the even filtration on $\ell$-adic algebraic $\K$-theory spectra \cite{hahn2022motivic, pstragowski2023perfect}. We will return to this circle of ideas in \cite{pstragowskindalgebraic}. 

\subsection{Strategy of proof} 

As explained above, Efrat shows in \cite[{Corollary 8.6, Theorem 12.5 and Theorem 15.1}]{efrat2025elementary} that the arithmetic form of the Elementary Type Conjecture is equivalent to the conjunction of the LEGO form and the Demu\v{s}kin conjecture.  Thus, we only have to prove \cref{theorem:introduction_elementary_type_conjecture_arithmetic_form}, and we describe the overall strategy here. 

We write $K$ for a field of characteristic different from $\ell$ and containing the primitive $\ell$-th root of unity, so that we have the norm residue isomorphism 
\[
\K^{M}_{\ast}(K)/\ell \simeq \Hrm^{\ast}(G_{K}, \fieldl) \simeq \Hrm^{\ast}(G_{K}(\ell), \fieldl)
\]
of $\fieldl$-algebras. The general idea is to show that any decomposition of this algebra into indecomposable pieces comes from a free product decomposition of the form required by the Elementary Type Conjecture. 

We recall that the category of graded, connected algebras is equivalent to the category of positively-graded non-unital algebras through the augmentation ideal functor 
\[
A \mapsto A_{+} \colonequals \bigoplus_{i > 0} A_{i}.
\]
Through this equivalence, decompositions of $A$ as a product 
\[
A \simeq A_{1} \times_{\fieldl} \ldots \times_{\fieldl} A_{n} 
\]
are in one-to-one correspondence with decompositions of the augmentation ideal 
\[
A_{+} \simeq I_{1} \oplus \ldots \oplus I_{n},
\]
as a direct sum of ideals, where $A_{i} = \fieldl \oplus I_{i}$. 

We will say that a graded ideal $I \subseteq A_{+}$ is \emph{indecomposable} if it is non-zero and it cannot be written as a direct sum of two nonzero graded ideals. If $A$ is generated in degree one and $A^{1}$ is finite-dimensional, then the augmentation ideal can always be written as a finite direct sum of indecomposable ideals. 

\begin{definition}
\label{definition:subgroup_realizing_a_summand_in_an_augmentation_ideal_decomposition}
Let $G$ be a profinite group and let $\Hrm^{\ast}(G, \fieldl)_{+} \simeq I_{1} \oplus \ldots \oplus I_{n}$ be a fixed decomposition of the augmentation ideal of its cohomology ring. We say that a subgroup $H$ \emph{realizes} $I_{i}$ if restriction induces an isomorphism 
\[
\Hrm^{\ast}(H, \fieldl) \simeq \Hrm^{\ast}(G, \fieldl) / (\bigoplus_{j \neq i} I_{j}). 
\]
\end{definition}

Suppose that we have a fixed decomposition $\Hrm^{\ast}(G, \fieldl)_{+} \simeq I_{1} \oplus \ldots \oplus I_{n}$ such that $I_{i}$ is realizable by a subgroup $G_{i} \subseteq G$ for each $1 \leq i \leq n$. Then the induced map 
\[
G_{1} \ast \ldots \ast G_{n} \rightarrow G 
\]
from the free product is a $\fieldl$-cohomology isomorphism. In particular, if $G$ is a pro-$\ell$ group, it is an isomorphism of groups. Thus, the problem of writing a pro-$\ell$ group as a free product can be split into the problem of decomposing the augmentation ideal and then realizing each summand. 

Somewhat miraculously, it turns out that each decomposition into indecomposable ideals can be realized by a collection of subgroups of the required form: 

\begin{theorem}[{\cref{theorem:end_of_paper_elementary_type_conjecture_arithmetic_form}}]
\label{theorem:introduction_strategy_section_each_decomposition_into_indecomposable_ideals_yields_an_arithmetic_elementary_type_decomposition}
Suppose that $G_{K}(\ell)$ is finitely generated and let 
\[
\Hrm^{\ast}(G_{K}, \fieldl)_{+} \simeq \Hrm^{\ast}(G_{K}(\ell), \fieldl)_{+} \simeq I_{1} \oplus \ldots \oplus I_{n} 
\]
be a decomposition of the augmentation ideal into indecomposable ideals. Then for each $1 \leq i \leq n$, $I_{i}$ is realizable by a subgroup $G_{i} \subseteq G_{K}(\ell)$ and moreover: 
\begin{enumerate}
    \item if $\dim(I_{i}^{1}) = 1$ and $\dim(I_{i}^{2}) = 0$, then $G_{i} \simeq \ZZ_{\ell}$, 
    \item if $\dim(I_{i}^{1}) = 1$ and $\dim(I_{i}^{2}) \neq 0$, then $\ell = 2$ and $G_{i} \simeq C_{2}$, 
    \item if $\dim(I_{i}^{1}) \geq 2$, then $G_{i}$ is a decomposition subgroup of a valuation on $K$ extending to $K(\ell)$ with a non-trivial inertia subgroup. 
\end{enumerate}
\end{theorem}

Both of the cases $(1)$ and $(2)$ are easy, with the second one using a classical criterion of Bass--Tate for when a homomorphism $K^{\times} \rightarrow \mathbf{F}_{2}$ encodes an ordering of $K$ \cite{bass1973k}. 

The hard part is dealing with the case of an indecomposable ideal $I \colonequals I_{i}$ with $\dim(I^{1}) \geq 2$, since in this case we have to produce a non-trivial valuation on $K$. The idea is to consider the composite 
\begin{equation}
\label{equation:introduction_composite_of_kummer_symbol_and_q}
\begin{tikzcd}
	{K^{\times}} & {\Hrm^{1}(G_{K}(\ell), \fieldl)} & {I^{1}}
	\arrow["{[-]}", from=1-1, to=1-2]
	\arrow["\pi", from=1-2, to=1-3]
	\arrow["q"', bend right=30, from=1-1, to=1-3]
\end{tikzcd}
\end{equation}
and to look for valuations that would make $q$ continuous with respect to the induced topology on the units. Here, the target is a finite-dimensional $\fieldl$ vector space, which we always consider with the discrete topology. 

One way in which a valuation $(K, u)$ can make (\ref{equation:introduction_composite_of_kummer_symbol_and_q}) continuous is when $q$ annihilates principal units; that is, if $q(1+m) = 0$ for each $m \in \mfrak_{K}$. In \cref{definition:q_compatible_valuation}, we define a valuation $u$ to be \emph{$q$-compatible} if this condition holds and moreover the residue field $k \colonequals k_{u}$ satisfies $\mathrm{char}(k) \neq \ell$. The trivial valuation satisfies these conditions, so such gadgets always exist. 

\S\ref{section:realization_by_decomposition_groups} is devoted to showing that if $u$ is a $q$-compatible valuation such that the inertia subgroup $I_{u} \subseteq G_{K}(\ell)$ associated to an extension to $K(\ell)$ is non-trivial, then the decomposition subgroup $D_{u} \subseteq G_{K}(\ell)$ realizes the ideal $I$. We do it in two steps, first showing that the morphism $\res \colon \Hrm^{\ast}(G_{K}(\ell), \fieldl) \rightarrow \Hrm^{\ast}(D_{u}, \fieldl)$ is a surjection whose kernel is generated by symbols of principal units. This doesn't yet require that the inertia group is non-trivial, but only that $\mathrm{char}(k_{u}) \neq \ell$. 

Since the projection $\pi$ we started with annihilates such Kummer symbols by $q$-compatibility, we deduce that the original ideal decomposition induces a decomposition 
\begin{equation}
\label{equation:introduction_induced_decomposition_of_the_augmentation_ideal_of_the_decomposition_subgroup} 
\Hrm^{\ast}(D_{u}, \fieldl)_{+} \simeq I \oplus \res(\bigoplus_{j \neq i} I_{j}). 
\end{equation}
We then verify that the second summand has to vanish using indecomposability of $I$ and Efrat's bounds on the annihilator of the cup product with a ramified class \cite[{Proposition 13.6}]{efrat2025elementary}. This finishes the case when $I_{u} \neq 1$, where such a ramified class always exists by \cite[{Lemma 4.1}]{efrat2025elementary}. 

A more interesting case is when there doesn't exist a $q$-compatible valuation on $K$ with non-trivial inertia. This happens, for example, for $\QQ_{\ell}(\zeta_{\ell})$ (in this case, $\Hrm^{\ast}(G_{\QQ_{\ell}(\zeta_{\ell})}(\ell), \fieldl)_{+}$ is indecomposable, so there is a unique choice of $q$). To obtain the needed $u$, we need to allow valuations with residue fields of characteristic $\ell$, as in the case of the usual $\ell$-adic valuation. 

As a first approximation, we let $u$ be a maximal $q$-compatible valuation; that is, one which cannot be further refined in the class of $q$-compatible valuations. We will obtain the needed valuation on $K$ by refining $u$ to the composite $w \circ u$ of valuations, where $w \colon k^{\times} \rightarrow \Gamma$ is a valuation of the residue field. Since the inertia group is trivial now, we have 
\[
\Hrm^{\ast}(G_{k}(\ell), \fieldl)_{+} \simeq \Hrm^{\ast}(D_{u}, \fieldl)_{+}
\]
and the decomposition (\ref{equation:introduction_induced_decomposition_of_the_augmentation_ideal_of_the_decomposition_subgroup}) allows us to view $I$ as an indecomposable ideal in the cohomology of $G_{k}(\ell)$. 

The next step is to construct a non-trivial valuation $w$ on the residue field $k$ for which the analogous map
\begin{equation}
\label{equation:introduction_composite_of_kummer_symbol_and_projection_onto_i1_for_the_residue_field}
k^{\times} \xrightarrow{[-]} \Hrm^{1}(G_{k}(\ell), \fieldl) \xrightarrow{\overline{\pi}} I^{1}
\end{equation}
(denoted $\overline{q}$) is continuous with respect to the residual valuation $w$. This is where the second hard input enters; in \cref{theorem:existence_of_a_non_trivial_valuation_compatible_with_projection_onto_an_indecomposable_ideal}, we construct a non-trivial valuation $w$ with this property essentially by hand. This is a general result about indecomposable ideals with finite-dimensional degree-one part in mod $\ell$ Milnor $K$-theory, and it only requires that $2 \leq \dim(I^{1}) < \infty$, with no restrictions on the characteristic. 

To construct the needed non-trivial\footnote{To check that the topology we construct is not the discrete topology, we make use of a classical result of Turnwald \cite[{Proposition 1.3}]{turnwald1994multiplicative}, which is itself an application of the celebrated Hales–Jewett theorem \cite{hales1963regularity}, a foundational result from Ramsey theory. We believe it would be an interesting problem to prove \cref{theorem:existence_of_a_non_trivial_valuation_compatible_with_projection_onto_an_indecomposable_ideal} without relying on these results.} valuation $w: k^{\times} \rightarrow \Gamma$, we first describe the corresponding topology, which we do by inducing it from the kernel of 
(\ref{equation:introduction_composite_of_kummer_symbol_and_projection_onto_i1_for_the_residue_field}) in the sense of K\"{o}nigsmann \cite{koenigsmann1995definable}. Explicitly, this is the coarsest topology which makes the needed composite continuous and on which affine bijections act by homeomorphisms. We then verify the conditions of a classical criterion of Kowalsky--D\"urbaum which describes when a given topology comes from a valuation. 

Once we have such a valuation $w$ in hand, we are almost done. Since $w$ is non-trivial, the composite $w \circ u$ is a proper refinement of $u$ and hence cannot be $q$-compatible by maximality. This gives us strong control over $w$, and in particular in \cref{lemma:if_inertia_trivial_a_residue_field_of_a_maximal_q_compatible_valuation_admits_a_rank_one_valuation} we show that one can replace $w$ by a coarsening and assume that it is a valuation of rank one.

Finally, in \cref{proposition:realization_by_decomposition_groups_of_refinements_of_a_maximal_compatible_valuation} we show that the decomposition subgroup
\[
D_{w \circ u} \subseteq G_{k}(\ell) \simeq D_{u} \subseteq G_{K}(\ell) 
\]
realizes the ideal $I$ and that the corresponding inertia subgroup is non-trivial. The key ingredient here is a recognition result of Efrat \cite[{Theorem 6.3}]{efrat2025elementary}, which we recall in \cref{theorem:conditions_detecting_finite_extensions_of_ql_zeta_l}, which gives conditions for an $\ell$-henselian field of mixed characteristic to be isomorphic, up to completion, to a finite extension of $\QQ_{\ell}(\zeta_{\ell})$. 

We apply this criterion to the $\ell$-henselization $k^{h, \ell}$ of the residue field, which then shows that
\[
D_{w\circ u} \simeq D_w \simeq G_{k^{h,\ell}}(\ell)
\]
is a Demu\v{s}kin group of $\ell$-adic type. Since for Demu\v{s}kin groups the augmentation ideal is already indecomposable, we deduce that this subgroup realizes $I$, and the finiteness of the residue field implies that the corresponding inertia group must be non-trivial.

\subsection{Notation}

We omit the coefficients and write $\Hrm^{\ast}(G) \colonequals \Hrm^{\ast}(G, \fieldl)$ for mod $\ell$ cohomology. We will generally be working with the Galois group $G_{K}(\ell) \colonequals \Gal(K(\ell)/K)$ of the maximal pro-$\ell$ extension, rather than the absolute Galois group $G_{K}$. In particular, if $u$ is a valuation on $K$, by the \emph{decomposition group} we mean the decomposition group associated to an extension of this valuation to $K(\ell)$, and similarly for inertia groups, so that $I_{u} \leq D_{u} \leq G_{K}(\ell)$. 

\subsection{Acknowledgements} 

I would like to thank Ben Antieau, Robert Burklund, Sanath Devalapurkar, Thomas Geisser, Jeremy Hahn, Lars Hesselholt, Shane Kelly, David Lee and Akhil Mathew for helpful discussions related to this project. 

\subsection{Statement on AI use} 

The results presented here are part of a long-running project on understanding the even filtration on algebraic $K$-theory of fields, and build upon the cumulative work of the author and several generations of AI models\footnote{ChatGPT 5.6-6.3, Claude Opus 5-5.5, and Claude Fable 5-5.2.}. The key breakthrough came when ChatGPT 6.3 proposed a proof of universal Koszulity\footnote{As we discuss in the Introduction, universal Koszulity is a consequence of the Elementary Type Conjecture, by the work of Min{\'a}{\v c}--Palaisti--Pasini--T{\^a}n \cite[Theorems~A--C]{minac2020enhanced}.} of Milnor $K$-theory at the prime two in the finitely generated case. An analysis of the underlying argument led to a proof of the Elementary Type Conjecture valid at all primes.

The proof presented here has been substantially reworked and simplified by the author, but we note that the key steps (namely, what we present as \cref{theorem:existence_of_a_non_trivial_valuation_compatible_with_projection_onto_an_indecomposable_ideal}, and the idea of using maximal $q$-compatible valuations) were already present in the original AI-generated argument. This manuscript itself was written by the author, with AI used only for proofreading and editing. 

\section{A valuation from an indecomposable ideal}

This section is devoted to the proof of \cref{theorem:existence_of_a_non_trivial_valuation_compatible_with_projection_onto_an_indecomposable_ideal}, which asserts the existence of certain non-trivial valuations compatible with the decomposition of the augmentation ideal in cohomology. 

This result will be later used in the proof of \cref{lemma:if_inertia_trivial_a_residue_field_of_a_maximal_q_compatible_valuation_admits_a_rank_one_valuation} (and subsequently \cref{proposition:realization_by_decomposition_groups_of_refinements_of_a_maximal_compatible_valuation}) as a starting ingredient in the construction of valuations realizing certain indecomposable ideals. We note that the methods we use in this section are largely orthogonal to those used in the rest of the paper, and on the first reading the reader can safely take this result on faith. 

\begin{theorem}
\label{theorem:existence_of_a_non_trivial_valuation_compatible_with_projection_onto_an_indecomposable_ideal}
Let $K$ be a field and let $\ell$ be a prime, possibly equal to the characteristic. Suppose that we have a decomposition
\[
(\mathrm{K}^{M}_{\ast}(K)/\ell)_{+}= I \oplus J
\]
as graded ideals and write $\pi$ for the projection in degree one and $q$ for the composite 
\[
\begin{tikzcd}
	{K^{\times}} & {{\K^{M}_1(K)/\ell}} & {I^{1}}
	\arrow[from=1-1, to=1-2]
	\arrow["\pi", from=1-2, to=1-3]
	\arrow["q"', bend right=30, from=1-1, to=1-3]
\end{tikzcd}
\]

Let $\mathcal{T}$ be the coarsest topology on $K$ for which $q$ is continuous, where we consider $I^{1}$ as a discrete topological space, and on which affine bijections act by homeomorphisms. If $I$ is indecomposable with $2 \leq \dim_{\mathbf{F}_{\ell}}(I^{1}) <\infty$, then $\mathcal{T}$ is induced by a nontrivial valuation.
\end{theorem}

We note that the construction of $\mathcal{T}$ is standard, and in the literature it is often referred to as the \emph{topology induced by $\ker(q)$}, see 
\cite[Definition~2.2]{koenigsmann1995definable}. The non-trivial claim is that this topology comes from a valuation\footnote{In fact, a priori it is not even clear that $\mathcal{T}$ makes $K$ into a topological field; i.e. that this topology is compatible with field operations.}. 

\begin{recollection}[{Subbasis of the topology}]
\label{recollection:subbasis_of_topology_t}
By \cite[{Theorem~3.3}]{dupont2017definable}, the topology $\mathcal T$ has a subbasis of sets of the form 
\[
    a\ker(q) + b= \{ ax+b \mid q(x) = 0 \}
\]
for $a\in K^\times, b \in K$. We note that $\mathcal T$ is Hausdorff since any two distinct points can be sent by an affine bijection into units in distinct fibres of $q$.
\end{recollection}

\begin{notation}
\label{notation:basis_of_nice_neighbourhoods_of_zero_in_the_q_topology_on_k}
Given a finite subset $A \subseteq K^{\times}$, we write 
\[
 U_A= \{ \ x \in K \setminus A : q(a-x)=q(a)\text{ for all } a\in A\ \}.
\]
Note that since $q$ is a homomorphism, we can alternatively write 
\[
 U_A= \{ \ x \in K \setminus A : q(1-\frac{x}{a})= q(1) \text{ for all } a\in A\ \} = \bigcap_{a \in A} a(1-\ker(q))
\]
By \cref{recollection:subbasis_of_topology_t}, as $A$ varies these sets form a basis of open neighbourhoods of zero. 
\end{notation}

\begin{lemma}
For every finite $A \subseteq K^{\times}$, $U_{A}$ is infinite. 
\end{lemma}

\begin{proof}
By Hausdorffness of the topology, if one of $U_{A}$ was finite, then by making $A$ larger we would be able to make it into a singleton. Thus, it's enough to show that each $U_{A}$ contains a non-zero element. 

Since a finite field has a cyclic multiplicative group, and hence cannot surject onto $I^{1}$ as assumed, $K$ is infinite. Since $\ker(q) \subseteq K^{\times}$ is of finite index, a classical result of Turnwald shows that there exists $c \in K^{\times}$ such that $1 - c/a \in \ker(q)$ for each $a \in A$ \cite[{Proposition 1.3}]{turnwald1994multiplicative}. Then $c \in U_{A}$, as needed. 
\end{proof}

\begin{corollary}
\label{corollary:the_topology_t_generated_by_an_ideal_decomposition_is_not_discrete}
The topology $\mathcal{T}$ is not discrete. 
\end{corollary}
It follows that any valuation that induces $\mathcal{T}$ is non-trivial, and to prove \cref{theorem:existence_of_a_non_trivial_valuation_compatible_with_projection_onto_an_indecomposable_ideal} we only have to show such a valuation exists. We will do so by using the classical criterion of Kowalsky--D\"urbaum
\cite[Theorem~B.1]{engler2005valued}, which states that a field topology satisfying the ``small products'' property
\begin{center}
\begin{minipage}{0.85\textwidth}
(For every neighbourhood $U$ of zero, there exists a neighbourhood $V$ of zero such that $ xy \in V$ implies that $x \in U$ or  $y \in U$).
\end{minipage}
\end{center}
either comes from a valuation or an embedding into the complex numbers. In our case, we verify this property using the basis of open neighbourhoods of \cref{notation:basis_of_nice_neighbourhoods_of_zero_in_the_q_topology_on_k}. 

Since the open neighbourhoods of the form $U_{A}$ are controlled by the equality
\[
q(a-x) = q(a) \in I^{1}
\]
it will be convenient to introduce a measure of how much exactly this equality fails in terms of the subspaces of $I^{1}$. 

\begin{definition}
\label{definition:obstruction_space_for_belonging_to_ua}
For a finite set $A \subseteq K^{\times}$ and every $x \in K$, we define the \emph{obstruction space} $X_{A}(x) \subseteq I^{1}$ by  
\[
X_{A}(x) \colonequals \begin{cases}
    \mathrm{span}_{a \in A}(q(a-x)-q(a)) \textnormal{ if } x \not\in A \\   I^{1} \textnormal{ if } x \in A. 
\end{cases}
\]
\end{definition}

To motivate the above, we observe that in terms of \cref{definition:obstruction_space_for_belonging_to_ua} the open neighbourhoods of zero of \cref{notation:basis_of_nice_neighbourhoods_of_zero_in_the_q_topology_on_k} are given by 
\[
U_{A} = \{ x \in K \setminus A \ |\ q(a-x) = q(a) \textnormal{ for all } a \in A \} = \{ x \in K \ | \ X_{A}(x) = 0 \}.
\]

The multiplicative structure on $I$ defines an orthogonality relation on subspaces of $I^{1}$. We will use this relation, together with the indecomposability of the ideal, to control the obstruction spaces $X_{A}(x)$.
\begin{notation}
For $u_{1}, u_{2} \in I^{1}$, we write $u_{1} \perp u_{2}$ if $u_{1} \cup u_{2} = 0$ inside $I^{2}$. For example, the Steinberg condition is saying exactly that 
\[
q(a) \perp q(1-a) 
\]
for every $a \in K \setminus \{ 0, 1 \}$. Similarly, for a linear subset $X \subseteq I^{1}$, we write
\[
X^{\perp} \colonequals \{ y \in I^{1} \ | \ x \perp y \textnormal{ for all } x \in X \}
\]
\end{notation}

\begin{lemma}
\label{lemma:for_indecomposable_ideals_the_orthogonal_complement_of_i1_vanishes}
We have $(I^{1})^{\perp} = 0$; that is, every element of $I^{1}$ which annihilates the whole ideal under cup products is zero. 
\end{lemma}

\begin{proof}
By contradiction, suppose that there exists a one-dimensional subspace $L \subseteq (I^{1})^{\perp}$ and choose a linear complement $C$ to $L$ in $I^{1}$. Then the ideals generated by $C$ and $L$ (the latter being one-dimensional since all products vanish) would give a direct sum decomposition of $I$, contradicting indecomposability. 
\end{proof}

The following lemma controls how much values of $q$ can change under translation by ``small'' (that is, contained in some fixed $U_{A}$) elements in terms of the product on $I$. 

\begin{lemma}
\label{lemma:translation_orthogonality}
Let $A\subseteq K^\times$ be a finite subset. For every $x \in K$, $b,c\in U_A \setminus \{ x \}$ we have
\[
 q(b-x)-q(c-x)\in X_A(x)^\perp.
\]
\end{lemma}

\begin{proof}
There are two cases: 
\begin{enumerate}
    \item If $x \in A$, we will show that $q(b-x) = q(c-x) = q(-x)$. Since $q$ is a homomorphism, after adding $q(-1)$ to each term the equalities are equivalent to 
    \[
    q(x-b) = q(x-c) = q(x) 
    \]
    which is exactly saying that $b, c \in U_{A}$. 
    \item If $x \notin A$, then for every $a \in A$ the Steinberg relation gives 
    \[
    q(b-x) - q(a-x) = q(\frac{b-x}{a-x}) \perp q(1-\frac{b-x}{a-x}) = q(a-b) - q(a-x) = q(a) - q(a-x) 
    \]
    where the last equality uses that $b \in U_{A}$. For the same reason, 
    \[
    q(c-x) - q(a-x) \perp q(a) - q(a-x). 
    \]
    Subtracting the second from the first we see that 
    \[
    q(b-x) - q(c-x) \perp q(a) - q(a-x). 
    \]
    As $a \in A$ was arbitrary, this gives exactly the claim. 
\end{enumerate}
\end{proof}
 
\begin{proposition}
\label{proposition:enlargement_of_obstruction_spaces_for_translation_change}
For every finite subset $A\subseteq K^\times$, there exists
a finite subset $B\subseteq K^\times$ containing $A$ such that
for every $x\in K$,
\[
 0\neq X_A(x)\subsetneq I^{1} \quad \Longrightarrow \quad X_A(x)\subsetneq X_B(x).
\]
\end{proposition}

\begin{proof}
Our strategy is to show that failure of the above statement would produce a nontrivial orthogonal decomposition of $I^{1}$ which extends to a decomposition of $I$ as a direct sum of ideals. The latter condition motivates the entire argument, so we begin by making it more concrete. 

Suppose that we have an orthogonal decomposition $I^{1} = X \oplus X^\perp$ and let $\rho \colon I^{1} \rightarrow I^{1}$ denote the projection onto $X^\perp$. By the universal property of $\K^{M}_{\ast}(K)/\ell$, the assignment $[t] \mapsto \rho(q(t))$ extends to an endomorphism of Milnor $K$-theory if and only if 
\begin{equation}
\label{equation:orthogonality_relation_defining_a_decomposition_of_ideals}
 \rho q(t)\perp\rho q(1-t)\qquad(t\in K\setminus\{0,1\}).
\end{equation}
If that's the case, then $I$ is a direct sum of ideals generated by $X$ and $X^\perp$. Indeed, these ideals sum to $I$ because the latter is generated in degree one. Moreover, since each ideal is spanned by products of its generators, the algebra endomorphism kills the first ideal and fixes the second, so their intersection is zero. 

The key observation is that (\ref{equation:orthogonality_relation_defining_a_decomposition_of_ideals}) is only a finite number of relations. To be more precise, since $I^{1}$ is finite, we can choose a finite subset $F \subseteq K \setminus \{0,1\}$ such that every Steinberg pair $(q(x), q(1-x))$ has a representative in $F$; that is, can be written in the form 
\[
(q(x), q(1-x)) = (q(f), q(1-f))
\]
for some $f \in F$. Since the topology $\mathcal{T}$ is not discrete by \cref{corollary:the_topology_t_generated_by_an_ideal_decomposition_is_not_discrete}, there exists $c \neq 0$ such that 
\[
c\in U _A \cap \bigcap_{f \in F} f^{-1} U_A.
\]
This means that $c \in U_{A}$ and $c f \in U_{A}$ for every $f \in F$. We claim that the finite set
\[
B \colonequals A \cup \{c\} \cup cF
\]
has the property in the statement. 

We argue by contradiction, so we suppose that for some $x\in K$ we have
\begin{equation}
\label{equation:x_a_set_becoming_larger_but_not_the_whole_thing}
0\neq X_A(x) = X_B(x) \subsetneq I^{1}.
\end{equation}
We will show this would imply that $X_{B}(x) \oplus X_{B}(x)^{\perp}$ extends to a direct sum decomposition of the ideal $I$, which is impossible by assumption. For brevity, we will write $X \colonequals X_{B}(x)$. 

The first inequality of (\ref{equation:x_a_set_becoming_larger_but_not_the_whole_thing}) implies that $x \not\in U_A$, and the second that $x \not\in B$. For each $f\in F$, we consider elements 
\[
 \alpha_f \colonequals q(fc-x)-q(c-x),\qquad
 \beta_f \colonequals q(c-fc)-q(c-x).
\]
The Steinberg relation applied to $(fc-x)/(c-x)$ gives
$\alpha_f\perp\beta_f$. Moreover, we have: 
\begin{enumerate}
    \item $\alpha_f \in X^\perp$ by
    \cref{lemma:translation_orthogonality},
    since $c,fc\in U_A$ 
    \item $\alpha_f \equiv q(f)$ and $\beta_f \equiv q(1-f)$ modulo $X$, since $q(a-x)\equiv q(a)$ modulo $X$ for every $a\in B$, in particular for $a = c, fc$. 
\end{enumerate}
These two properties of $\alpha_{f}$ give that 
\[
q(f) \in X + X^\perp
\]
for every $f\in F$. Since the $q(f)$ span $I^{1}$ by our choice of $F$, we deduce that $I^{1} = X + X^\perp$. Moreover, 
\[
X^{\perp} \cap X \subseteq (X_{B}(x) + X_{B}(x)^\perp)^{\perp} = (I^{1})^{\perp} 
\]
which vanishes by \cref{lemma:for_indecomposable_ideals_the_orthogonal_complement_of_i1_vanishes}. Thus, we in fact have 
\[
I^{1} \simeq X \oplus X^{\perp}. 
\]

Now, let $\rho \colon I^{1} \to X^\perp \subseteq I^{1}$ denote the projection along $X$. Again using the two properties above, we see that 
\[
\alpha_{f} = \rho(\alpha_{f}) = \rho(q(f)), \quad \rho(\beta_{f}) = \rho(q(1-f))
\]
Since $\alpha_f \in X^{\perp}$, we obtain
\[
 \rho q(f) \cup \rho q(1-f) = \rho(\alpha_{f}) \cup \rho(\beta_{f}) = \alpha_{f} \cup \rho(\beta_{f}) = \alpha_{f} \cup \beta_{f} = 0 
\]
By our choice of $F$, we in fact have 
\[
\rho q(x) \perp \rho q(1-x)
\]
for every $x \in K \setminus \{ 0, 1 \}$ so that $X \oplus X^{\perp}$ extends to a decomposition of $I$ as a sum of ideals. Since $X \neq 0$, we must have $X = I^{1}$, which contradicts our assumption that $X = X_{B}(x) \neq I^{1}$ and ends the argument. 
\end{proof}

\begin{corollary}
\label{corollary:every_ua_neighbourhood_has_a_refinement_with_obstructions_either_zero_or_the_whole_thing}
For every finite subset $A\subseteq K^\times$, there exists
a finite subset $B \subseteq K^\times$ containing $A$ such that
for every $x\in K$, either $X_{A}(x) = 0$ or $X_{B}(x) = I^{1}$. 
\end{corollary}

\begin{proof}
This follows from applying \cref{proposition:enlargement_of_obstruction_spaces_for_translation_change} $(\dim_{\mathbf{F}_{\ell}}(I^{1})-1)$-many times.
\end{proof}

Note that since $q \colon K^{\times} \rightarrow I^{1}$ is continuous, it is constant in \emph{some} open neighbourhood of any $x \in K^{\times}$, which by translation we can then identify with a neighbourhood $M$ of zero. The following shows that such an $M$ can be chosen uniformly in $x$, assuming that the latter itself is not too small. 

\begin{lemma}
\label{lemma:uniform_invariance_under_small_translations}
For every neighbourhood $N$ of zero, there exists a smaller neighbourhood $M \subseteq N$ such that 
\[
 q(x-m)=q(x)
\]
for all $x \notin N,\ m\in M$. 
\end{lemma}

\begin{proof}
We choose a finite subset $A\subseteq K^\times$ such that $U_A \subseteq N$. By \cref{corollary:every_ua_neighbourhood_has_a_refinement_with_obstructions_either_zero_or_the_whole_thing}, we can find a finite set $B \supseteq A$ such that 
\[
 X_B(x)= I^{1} \qquad\text{for all } x \notin N,
\]
We claim that $M \colonequals U_{B}$ has the required property. Indeed, for $x\notin N$ and $m \in M$, applying \cref{lemma:translation_orthogonality} to $m, 0\in U_{B}$ gives
\[
q(m-x)-q(-x) \in X_B(x)^\perp = (I^{1})^{\perp}. 
\]
Since $I$ is indecomposable, the last term vanishes so that $q(m-x) = q(-x)$, which after adding $q(-1)$ becomes the desired $q(x-m) = q(x)$. 
\end{proof}

\begin{corollary}
\label{corollary:uniform_convergence_of_quotients_to_zero}
For every neighbourhood $N$ of zero
\begin{equation}
 \frac{z}{x}\longrightarrow 0
 \quad\text{as }z\longrightarrow 0,
\end{equation}
uniformly for $x \notin N$. That is, for every neighbourhood $M$ of zero there exists another neighbourhood $O$ such that $z \in O \Rightarrow \frac{z}{x} \in M$ for all $x \not\in N$. 
\end{corollary}

\begin{proof}
Fix $a\in K^\times$. Since $z/a\to 0$ as $z\to 0$, applying \cref{lemma:uniform_invariance_under_small_translations} to cancel $q(x) - q(x-\frac{z}{a})$ yields 
\[
q(a-z/x) = q( \frac{a}{x}(x-z/a)) = q(a)-q(x)+q(x-\frac{z}{a}) = q(a) 
\]
for all sufficiently small $z$, independently of $x \notin N$. However, the open sets $U_{A}$ in the basis of open neighbourhoods of the identity are defined by finitely many such equalities, and the result follows. 
\end{proof}

We are ready to prove the main result of this section. 

\begin{proof}[Proof of \cref{theorem:existence_of_a_non_trivial_valuation_compatible_with_projection_onto_an_indecomposable_ideal}]
We verify the conditions of the classical Kowalsky--D\"urbaum recognition result \cite[Theorem~B.1]{engler2005valued}, which states that any topology $\mathcal{T}$ on $K$ that makes it into a topological field and satisfies the condition 
\begin{center}
(For every neighbourhood $U$ of zero, there exists a neighbourhood $V$ of zero such that $ xy \in V$ implies that $x \in U$ or  $y \in U$).
\end{center}
either comes from a valuation or from an embedding into the complex numbers. The centered condition follows immediately from \cref{corollary:uniform_convergence_of_quotients_to_zero} by taking $N \colonequals U$, $M \colonequals U$, $V \colonequals O$. 

It remains to verify continuity of the field operations, which we do one by one: 
\begin{enumerate}
    \item (\emph{Addition}) We only show continuity of addition $K \times K \rightarrow K$ at zero, which since $\mathcal{T}$ is invariant under translation implies continuity everywhere. Let $A \subseteq K^{\times}$ be a finite set and $U_{A}$ the corresponding neighbourhood of zero. For any $a \in A$, $a \not\in U_{A}$, and since the topology is Hausdorff, for $b$ small enough we have that $a-b$ avoids an open neighbourhood of zero. Applying \cref{lemma:uniform_invariance_under_small_translations} twice we see that 
    \[
     q(a-(b+c)) = q((a-b)-c) = q(a-b) = q(a)
    \]
    when $b, c$ are small enough. Arranging that this holds for the finitely many $a \in A$ is exactly saying that $b+c \in U_{A}$, as needed. 
    \item (\emph{Subtraction}) Follows immediately from addition and from the affine map $x \mapsto -x$ being a homeomorphism by construction. 
    \item (\emph{Division}) We fix $x \in K, y \in K^{\times}$ and show continuity of division $K \times K^{\times} \rightarrow K$ at $(x, y)$. This is equivalent to showing that 
    \[
\frac{x-a}{y-b} - \frac{x}{y} = \frac{(x-a)-(\frac{x}{y})(y-b)}{y-b},
    \]
    is a continuous function of $a, b$ at $(0, 0)$. This follows from the continuity of translation, continuity of subtraction done above, and \cref{corollary:uniform_convergence_of_quotients_to_zero} which applies since the denominator $y-b$ stays away from some neighbourhood of zero when $b$ is sufficiently small. 
    \item (\emph{Multiplication}) If $y \neq 0$, continuity of multiplication at $(x, y)$ follows from that of division since $xy = \frac{x}{\frac{1}{y}}$. If $y = 0$, then instead we can write $xy = x(y+1) -x = \frac{x}{\frac{1}{y+1}}-x$.  
\end{enumerate}

This verifies the condition of the Kowalsky--D\"urbaum result, so that the topology $\mathcal{T}$ either comes from a valuation or from an embedding into the complex numbers. We claim that the latter is impossible, which will finish the proof. 

Indeed, assume by contradiction that $\mathcal{T}$ is induced from an embedding $K \hookrightarrow \mathbf{C}$ and let $\hat{K} \subseteq \mathbf{C}$ be the closure, so that either $\hat{K} = \mathbf{R}$ or $\hat{K} = \mathbf{C}$. The closure of the open subgroup $\ker(q) \subseteq K^{\times}$ determines an open subgroup $\widehat{\ker(q)} \subseteq \mathbf{R}^{\times}$ or $\widehat{\ker(q)} \subseteq \mathbf{C}^{\times}$ of the same index $|I^{1}| = \ell^{\dim(I^{1})} \geq \ell^{2}$. Since $\ell^2 > 2$, such open subgroups don't exist. 
\end{proof}

\section{Realization by decomposition groups, tame characteristic}
\label{section:realization_by_decomposition_groups}

Throughout this section and until the end of the paper, $K$ denotes a field of characteristic not $\ell$, satisfying $\zeta_{\ell} \in K$ and such that $G_{K}(\ell)$ is finitely generated. The norm residue isomorphism then implies that 
\[
\Hrm^{\ast}(G_{K}(\ell)) \simeq \Hrm^{\ast}(G_{K}) \simeq \K^{M}_{\ast}(K)/\ell 
\]
To prove \cref{theorem:introduction_strategy_section_each_decomposition_into_indecomposable_ideals_yields_an_arithmetic_elementary_type_decomposition}, we have to show that every indecomposable ideal $I$ arising in a decomposition of the augmentation ideal and satisfying $\dim(I^{1}) \geq 2$ can be realized as cohomology of a decomposition group associated to a non-trivial valuation. 

In this section, we introduce the key notion of a \emph{$q$-compatible valuation}, and build on the work of Efrat to show that whenever $u$ is a $q$-compatible valuation such that the inertia group is non-trivial, then $D_{u}$ automatically realizes $I$, see \cref{proposition:for_q_compatible_valuations_with_u_of_dim_at_least_two_and_non_trivial_inertia_decomposition_subgroup_is_a_realization}. 

We note that part of the definition of being $q$-compatible is that $u(\ell) = 0$, so that the residue field is again of characteristic not $\ell$. In this sense, this section deals only with tame ramification. In general, not every ideal $I$ can be realized by such a valuation, and we deal with the remaining wild case in the next section. 

\begin{notation}
For a valuation $u$ on $K$, we write $\mfrak_{u} \subseteq \Ocal_{u}$ for the maximal ideal and valuation ring, and 
\[
k_{u} \colonequals \Ocal_{u}/\mfrak_{u}
\]
for the residue field. Instead of the separable closure, we will generally work with the maximal pro-$\ell$ Galois extension $K(\ell)$. In particular, we use
\[
I_u \subseteq D_u \subseteq G_{K}(\ell) = \Gal(K(\ell)/K)
\]
to denote the inertia and decomposition groups of a chosen prolongation of $u$ to $K(\ell)$. 
\end{notation}

\begin{recollection}[{$\ell$-henselian fields, \cite[{\S 4.2}]{engler2005valued}}]
We recall that a valued field $(K, u)$ is said to be $\ell$-\emph{henselian} if the extension of the valuation to $K(\ell)$ is unique. Any valued field admits an initial morphism into an $\ell$-henselian field, explicitly given by 
\[
K^{h, \ell} \colonequals K(\ell)^{D_u}
\]
We recall that $K^{h, \ell}$ can be embedded into the henselization and hence it is immediate over $K$ in the sense of \cite[Theorem~5.2.5]{engler2005valued}; that is, the inclusion $K \hookrightarrow K^{h, \ell}$ induces an isomorphism on residue fields and value groups, thus 
\begin{equation}
\label{equation:units_of_the_field_modulo_principal_units_unchanged_by_ell_henselization}
K^{\times} / (1 + \mfrak_{K}) \simeq (K^{h, \ell})^{\times} / (1+ \mfrak_{K^{h,\ell}}). 
\end{equation}
Note that $K(\ell) = (K^{h, \ell})(\ell)$ and $G_{K^{h, \ell}}(\ell) = D_u$. 
\end{recollection}

From our perspective, the key property of $\ell$-henselian fields is the following well-known fact which appears for example in \cite[Proposition~A.11]{boissonneau2022combinatorial}. We include the short argument here for completeness.

\begin{lemma}
\label{lemma:units_of_the_form_1_plus_lsquare_m_are_lth_powers_in_the_l_henselization}
Let $(K, u)$ be an $\ell$-henselian valued field containing a primitive $\ell$-th root of unity. Then
\[
1 + \ell^2 \mfrak_K \subseteq K^{\times \ell}.
\]
\end{lemma}

\begin{proof}
For $a\in\mfrak_K$, the integral polynomial
\[
f(x) = \frac{(1+\ell x)^\ell-1}{\ell^2}-a
\]
splits over $K(\ell)$ by Kummer theory. Since $f(0)=-a$ and $f'(0)=1$, the claim follows from $\ell$-henselianity by \cite[Theorem~4.2.3]{engler2005valued}.
\end{proof}

Note that when $u(\ell) = 0$, then the subgroup appearing on the left of \cref{lemma:units_of_the_form_1_plus_lsquare_m_are_lth_powers_in_the_l_henselization} coincides with the subgroup $1 + \mfrak_{K}$ of principal units. This leads to the following explicit description of Galois cohomology of the $\ell$-henselization.

\begin{lemma}
\label{lemma:description_of_restriction_in_cohomology_to_decomposition_group_associated_to_a_valuation_of_residue_characteristic_not_l}
Let $(K, u)$ be a valued field such that $u(\ell) = 0$ and let $K^{h, \ell}$ be the corresponding $\ell$-henselization. We consider the restriction homomorphism $\res \colon \Hrm^{\ast}(G_{K}(\ell)) \rightarrow  \Hrm^{\ast}(G_{K^{h, \ell}}(\ell))$. Then 
\begin{enumerate}
    \item the restriction is surjective, 
    \item its kernel coincides with the ideal $P \colonequals ([1 + x] \ | \ x \in \mfrak_{K})$ generated by Kummer symbols of principal units, 
\end{enumerate}
\end{lemma}

\begin{proof}
Both sides are generated in degree one by Bloch-Kato, and we have identifications 
\[
K^{\times} / K^{\times \ell} \simeq \Hrm^{1}(G_{K}(\ell)) \rightarrow  \Hrm^{1}(G_{K^{h, \ell}}(\ell)) \simeq (K^{h, \ell})^{\times}/ (K^{h, \ell})^{\times \ell}.      
\]
Since $\ell$ is a unit of the valuation ring by assumption, all principal units of $K^{h, \ell}$ are $\ell$-th powers by \cref{lemma:units_of_the_form_1_plus_lsquare_m_are_lth_powers_in_the_l_henselization}. Then (\ref{equation:units_of_the_field_modulo_principal_units_unchanged_by_ell_henselization}) gives surjectivity, and shows that $P \subseteq \ker(\res)$, so that we have an induced surjection
\begin{equation}
\label{equation:map_on_cohomology_into_l_henselization_along_q_compatible_map_factors_through_quotient_by_principal_units}
\Hrm^{\ast}(G_{K}(\ell)) / P \rightarrow \Hrm^{\ast}(G_{K^{h, \ell}}(\ell)) 
\end{equation}
which is an isomorphism in degree one. 

Since the target of (\ref{equation:map_on_cohomology_into_l_henselization_along_q_compatible_map_factors_through_quotient_by_principal_units}) is quadratic, to show that it is an isomorphism it is enough to verify that the unique inverse in degree one preserves Steinberg relations. To see this, suppose that $a \in K^{h, \ell} \setminus \{ 0, 1 \}$. We have to verify that the unique preimages $x, y \in(\Hrm^\ast(G_K(\ell))/P)^1$ of $[a]$ and $[1-a]$ satisfy $x \cup y= 0$. 

By symmetry, we can assume that $u(a) \geq u(1-a)$. Since $K \rightarrow K^{h, \ell}$ is an isomorphism on value groups and residue fields, we can choose $\tilde{a} \in K$ such that $u(a-\tilde{a}) > u(a)$, which then also gives 
\[
u((1-a) - (1-\tilde{a})) = u(\tilde{a}-a )> u(a) \geq u(1-a).
\]
It follows that $\frac{\tilde{a}}{a}$ and $\frac{1-\tilde{a}}{1-a}$ are principal units, and since the latter are $\ell$-th powers in $K^{h, \ell}$, we have $[a] = \res([\tilde{a}])$ and $[1-a] = \res([1-\tilde{a}])$. Thus, $x \cup y = [\tilde{a}] \cup [1-\tilde{a}] = 0$ as needed. 
\end{proof}

In the rest of this section, we assume that we are given a decomposition 
\[
\Hrm^{\ast}(G_{K}(\ell), \fieldl)_{+} \simeq (\K^{M}_{\ast}(K)/\ell)_{+} \simeq I \oplus J
\]
of the augmentation ideals such that $I$ is indecomposable. We write $\pi \colon \Hrm^{1}(G_{K}(\ell)) \rightarrow I^{1}$ for the corresponding projection and $q \colonequals \pi \circ [-] \colon K^{\times} \rightarrow I^{1}$ for its composite with the Kummer symbol. We will study valuations on $K$ that are compatible with this data in the following sense: 

\begin{definition}
\label{definition:q_compatible_valuation}
We say that a valuation $u$ on $K$ is \emph{$q$-compatible} if: 
\begin{enumerate} 
\item $q$ annihilates principal units; that is, $q(1 + x) = 0$ for $x \in \mfrak_{K}$, 
\item $u(\ell) = 0$; that is, the residue field is of characteristic $\mathrm{char}(k_{u}) \neq \ell$. 
\end{enumerate}
\end{definition}

\begin{example}
\label{example:the_trivial_valuation_is_q_compatible}
The trivial valuation $u$ is $q$-compatible, since then $k_{u} \simeq K$, which is of characteristic different from $\ell$ by assumption, and $1 \in K $ is the only principal unit.
\end{example}

\begin{lemma}
\label{lemma:for_a_q_compatible_valuation_q_factors_through_h1_of_l_henselization_and_we_get_a_decomposition_of_the_target}
Let $u$ be a $q$-compatible valuation on $K$. Then
\begin{enumerate}
    \item the projection $\pi \colon \Hrm^{1}(G_{K}(\ell)) \rightarrow I^{1}$ factors uniquely through $\overline{\pi} \colon \Hrm^{1}(G_{K^{h, \ell}}(\ell)) \rightarrow I^{1}$,
    \item we have a direct sum decomposition
    \[
    (\Hrm^{\ast}(G_{K^{h, \ell}}(\ell)))_{+} \simeq \res(I) \oplus \res(J)
    \]
    and restriction induces an isomorphism
    \[
    \Hrm^{*}(G_{K}(\ell))/J \simeq \Hrm^{*}(G_{K^{h, \ell}}(\ell))/\res(J).
    \] 
\end{enumerate}
\end{lemma}

\begin{proof}
By \cref{lemma:description_of_restriction_in_cohomology_to_decomposition_group_associated_to_a_valuation_of_residue_characteristic_not_l}, $\ker(\res)$ is the ideal generated by Kummer classes of principal units. By $q$-compatibility, these symbols lie in $J^{1} = \ker(\pi)$, so that we have the required factorization and $\ker(\res) \subseteq J$. The latter implies that 
\[
(\Hrm^{\ast}(G_{K^{h, \ell}}(\ell)))_{+} \simeq (\Hrm^{\ast}(G_{K}(\ell)))_{+} / \ker(\res) \simeq (I \oplus J) / \ker(\res) \simeq I \oplus (J/\ker(\res)) \simeq \res(I) \oplus \res(J).
\]
\end{proof}

\begin{proposition}
\label{proposition:for_q_compatible_valuations_with_u_of_dim_at_least_two_and_non_trivial_inertia_decomposition_subgroup_is_a_realization}
Let $u$ be a $q$-compatible valuation and suppose that $\dim_{\fieldl}(I^{1}) \geq 2$ and $I_{u} \neq 1$. Then 
\[
\Hrm^{\ast}(D_{u}) \simeq \Hrm^{\ast}(G_{K^{h, \ell}}(\ell)) \simeq \Hrm^{\ast}(G_{K}(\ell))/J;
\]
that is, the subgroup $D_{u}$ realizes the ideal $I$ in the sense of \cref{definition:subgroup_realizing_a_summand_in_an_augmentation_ideal_decomposition}.
\end{proposition}

\begin{proof}
By the decomposition result of \cref{lemma:for_a_q_compatible_valuation_q_factors_through_h1_of_l_henselization_and_we_get_a_decomposition_of_the_target}, it is enough to show that $\res(J)^{1} = 0$. 

We will say that a class $x \in \Hrm^{1}(D_{u})$ is \emph{ramified} if its restriction to the inertia subgroup $I_{u} \subseteq D_{u}$ is non-zero. By \cite[{Proposition 6.1, Definition 13.1 and Proposition 13.6}]{efrat2025elementary}, the annihilator of every ramified $x$ satisfies
\begin{equation}
\label{equation:efrats_identity_for_the_annihilator_of_inertia_detecting_class}
\mathrm{ker}(x \cup - \colon \Hrm^{1}(D_{u}) \rightarrow \Hrm^{2}(D_{u})) \subseteq \mathrm{span}_{\F_{\ell}}(x + [-1]),
\end{equation}
where $[-1]$ is the Kummer symbol of $-1$. Since $\mathrm{char}(k_{u}) \neq \ell$ by assumption, $[-1]$ is unramified and we deduce that:
\begin{enumerate}
    \item a ramified class annihilates a space of dimension at most one and 
    \item a ramified class annihilates no nonzero unramified class.
\end{enumerate}
We identify $I^{1}$ with $\res(I)^{1}$. Since $I^{1}$ and $\res(J)^{1}$ are orthogonal under the cup product and $\dim_{\fieldl}(I^{1}) \geq 2$, the first property shows that all elements of $\res(J)^{1}$ are unramified. 

Since $I_{u} \neq 1$, there exists a ramified class $x$ by \cite[{Lemma 4.1 and Proposition 6.1}]{efrat2025elementary}, and by the previous paragraph we can assume that $x \in I^{1}$. In this case, $x$ annihilates all of $\res(J)^{1}$, thus $\res(J)^{1} = 0$ by the second property above.
\end{proof}

\section{The case of wild ramification and the final conclusion}

In this section, we finish the proof of realizability of indecomposable ideals and complete the proof of the Elementary Type Conjecture. 

As before, we assume that we have a decomposition 
\[
\Hrm^{\ast}(G_{K}(\ell), \fieldl)_{+} \simeq I \oplus J
\]
with $I$ indecomposable and $\dim(I^{1}) \geq 2$, and we write $q \colon K^{\times} \rightarrow I^{1}$ for the composite of the Kummer symbol and projection. Recall that a valuation $u$ is $q$-compatible if $\mathrm{char}(k_u) \neq \ell$ and $q$ annihilates principal units. In \cref{proposition:for_q_compatible_valuations_with_u_of_dim_at_least_two_and_non_trivial_inertia_decomposition_subgroup_is_a_realization} we had shown that if the inertia subgroup $I_{u}$ is non-trivial, then the decomposition subgroup $D_{u}$ realizes $I$.

In this section, we show any $q$-compatible valuation can always be refined to a valuation realizing $I$, possibly with wild ramification and hence not $q$-compatible itself. The key idea is to start the search at a $q$-compatible valuation $u$ which is maximal. 

By considering the composite $w \circ u$ with a suitable non-trivial valuation $w$ on the residue field, which we know exists by \cref{theorem:existence_of_a_non_trivial_valuation_compatible_with_projection_onto_an_indecomposable_ideal}, we obtain a refinement of $u$ which can no longer be $q$-compatible by maximality. This gives strong constraints on $w$, and an application of Efrat's recognition result for $\ell$-adic local fields, which we recall as  \cref{theorem:conditions_detecting_finite_extensions_of_ql_zeta_l}, finishes the argument. 

\begin{definition}
\label{definition:maximal_q_compatible_valuation}
We say that a $q$-compatible valuation $u$ is \emph{maximal} if it is a maximal element in the poset of $q$-compatible valuations with respect to the refinement relation.
\end{definition}

We had seen in \cref{example:the_trivial_valuation_is_q_compatible} that the trivial valuation is $q$-compatible, so their set is non-empty. Moreover, every $q$-compatible valuation admits a maximal $q$-compatible refinement by Zorn's lemma. Indeed, the intersection of a chain of valuation rings is again a valuation ring whose maximal ideal is the union of their maximal ideals.

\begin{recollection}[{The composite valuation}]
\label{recollection:the_composite_valuation}
Let $u$ be a valuation on a field $K$, $\Ocal_{K, u}$ the corresponding valuation ring and $\pi_u \colon \Ocal_{K, u} \rightarrow k_{u}$ the projection onto the residue field. 

If $w$ is a valuation on $k_{u}$ with valuation ring $\Ocal_{k_{u}, w}$, then there is a unique valuation $w \circ u$ on $K$ whose valuation ring is given by $\Ocal_{K, w \circ u} \colonequals \pi_u^{-1}(\Ocal_{k_{u}, w})$, see \cite[\S2.3, p.~45]{engler2005valued}. Note that $w \circ u$ is a refinement of $u$ by construction. 
\end{recollection}

\begin{notation}
Let $u$ be a maximal $q$-compatible valuation, and suppose that $I_{u} =1$. Then the projection $D_{u} \rightarrow G_{k}(\ell)$, where $k \colonequals k_{u}$ is the residue field, is an isomorphism. We will write $\phi$ for the composite 
\[
\begin{tikzcd}[column sep=large]
    \Hrm^{\ast}(G_K(\ell))
        \arrow[r, "\mathrm{res}"]
        \arrow[rr, bend left=30, "\phi"]
    & \Hrm^{\ast}(D_u)
    & \Hrm^{\ast}(G_k(\ell))
        \arrow[l, "\mathrm{inf}"', "\sim"]
\end{tikzcd}
\]
of restriction and the inverse of the inflation isomorphism. In these terms, \cref{lemma:for_a_q_compatible_valuation_q_factors_through_h1_of_l_henselization_and_we_get_a_decomposition_of_the_target} yields a decomposition 
\[
\Hrm^{\ast}(G_{k}(\ell))_{+} \simeq I \oplus \phi(J)
\]
Note that we use a slightly abusive notation and identify $I \simeq \phi(I)$, since $\phi$ is an isomorphism after taking quotients by $J$ and $\phi(J)$, respectively. We write $\overline{\pi} \colon \Hrm^{1}(G_{k}(\ell)) \rightarrow I^{1}$ for the projection onto the degree one part of $I$ and $\overline{q} \colonequals \overline{\pi} \circ [-] \colon k^{\times} \rightarrow I^{1}$ for its composite with the Kummer symbol. For $a \in \Ocal_{u}^{\times}$, we have $\phi([a]) = [\overline{a}]$, so that $q(a) = \overline{q}(\overline{a})$. 
\end{notation} 

\begin{lemma}
\label{lemma:if_inertia_trivial_a_residue_field_of_a_maximal_q_compatible_valuation_admits_a_rank_one_valuation}
Let $u$ be a maximal $q$-compatible valuation and suppose that $I_{u} = 1$. Then the residue field $k_{u}$ admits a rank one valuation $w \colon k_{u}^{\times} \rightarrow \Gamma$ such that the composite \begin{equation}
\label{equation:composite_function_on_units_of_the_residue_field_in_rank_one_valuation_existence_lemma}
    \overline{q} \colon k^{\times} \xrightarrow{[-]} \Hrm^{1}(G_{k}(\ell)) \xrightarrow{\overline{\pi}} I^{1}
\end{equation}
is continuous. 
\end{lemma}

\begin{proof}
By \cref{theorem:existence_of_a_non_trivial_valuation_compatible_with_projection_onto_an_indecomposable_ideal}, there exists a non-trivial valuation $w$ on $k$ such that (\ref{equation:composite_function_on_units_of_the_residue_field_in_rank_one_valuation_existence_lemma}) is continuous. We fix a choice of one such valuation. We will show that a suitable coarsening of $w$ is rank one. Since nontrivial coarsenings don't change the underlying topology \cite[{Theorem 2.3.4, pp. 46–47}]{engler2005valued}, the needed continuity will still hold. 

We choose an element $c \in \Gamma_{k}$ of the value group such that $c > w(\ell)$ and such that $w(x) > c$ implies $\overline{q}(1+x) = 0$. The latter is possible because we arranged that (\ref{equation:composite_function_on_units_of_the_residue_field_in_rank_one_valuation_existence_lemma}) is continuous. We claim that no proper convex subgroup $\Delta \subseteq \Gamma$ can contain $c$. To see this, note that if that was the case, then the composite $w_{\Delta} \circ u$ with the corresponding coarsening $w_{\Delta}$ would be a $q$-compatible refinement of $u$. This contradicts the maximality of $u$, hence $c \not\in \Delta$. 

It follows that the union $\Delta_{\mathrm{max}}$ of all proper convex subgroups of $\Gamma$ is also a proper convex subgroup, since $c \not\in \Delta_{\mathrm{max}}$. Thus, by replacing the original $w$ with the composite 
\[
k^{\times} \rightarrow \Gamma_{k} \rightarrow \Gamma_{k} / \Delta_{\mathrm{max}} 
\]
we can assume that the valuation group of $k$ doesn't have any nonzero proper convex subgroups; that is, that it is a rank one valuation. 
\end{proof}

The reason to reduce to the case of valuations of rank one is so that we can apply a recognition result due to Efrat in \cite{efrat2025elementary}. For the convenience of the reader, and to recall the needed assumptions, we state the rank-one case needed here: 

\begin{theorem}[{Efrat}]
\label{theorem:conditions_detecting_finite_extensions_of_ql_zeta_l}
Let $(K, v)$ be an $\ell$-henselian valued field of mixed characteristic $(0,\ell)$ containing a primitive $\ell$-th root of unity. Moreover, suppose that: 
\begin{enumerate}
\item $v$ has rank one, 
\item $G_{K}(\ell)$ is finitely generated, and not a free pro-$\ell$ group, 
\end{enumerate}
Then the completion $\widehat K$ is a finite extension of $\mathbf Q_\ell(\zeta_\ell)$ and restriction induces an isomorphism $G_{\widehat K}(\ell) \simeq G_K(\ell)$. In particular, the residue field of $K$ is finite and $G_{K}(\ell)$ is a Demu\v{s}kin pro-$\ell$ group.
\end{theorem}

\begin{proof}
Since $v$ has rank one, its only coarsening of residue characteristic zero is the trivial valuation. Thus Efrat's \cite[Theorem~6.3]{efrat2025elementary} applies, where we can exclude the second alternative since we assume $G_{K}(\ell)$ is not free. The claim that $G_{K}(\ell)$ is Demu\v{s}kin is a classical calculation of the Galois cohomology of local fields. 
\end{proof}

\begin{proposition}
\label{proposition:realization_by_decomposition_groups_of_refinements_of_a_maximal_compatible_valuation}
Suppose that $G_{K}(\ell)$ is finitely generated and that $\Hrm^{\ast}(G_{K}(\ell), \fieldl)_{+} \simeq I \oplus J$ is a decomposition into graded ideals with $I$ indecomposable and $\dim(I^{1}) \geq 2$. Then for any $q$-compatible valuation $u$ there exists a (not necessarily $q$-compatible) refinement $v$ such that 
\begin{enumerate}
    \item the inertia subgroup $I_{v} \neq 1$ is non-trivial, 
    \item the decomposition group $D_{v}$ realizes the ideal $I$. 
\end{enumerate}
In particular, there exists a valuation $v$ with these two properties. 
\end{proposition}

\begin{proof}
We can assume that $u$ is a maximal $q$-compatible valuation. If $I_{u} \neq 1$, then the realization follows from  \cref{proposition:for_q_compatible_valuations_with_u_of_dim_at_least_two_and_non_trivial_inertia_decomposition_subgroup_is_a_realization}. We thus only have to deal with the case of $I_{u} = 1$, in which case the residue field $k \colonequals k_{u}$ admits a rank one valuation $w$ by \cref{lemma:if_inertia_trivial_a_residue_field_of_a_maximal_q_compatible_valuation_admits_a_rank_one_valuation}. 

Since $w$ has rank one, its completion is henselian \cite[Theorem~1.3.1]{engler2005valued}. Since the $\ell$-henselization $k^{h, \ell}$ embeds into the completion, $k$ is dense in it. As the $\ell$-th powers are open in the units of the $\ell$-henselization by \cref{lemma:units_of_the_form_1_plus_lsquare_m_are_lth_powers_in_the_l_henselization}, density shows that the restriction map 
\begin{equation}
\label{equation:surjective_map_from_h1_of_residue_field_to_the_residue_decomposition_group_in_proof_of_non_triviality_of_the_inertia}
\Hrm^{1}(G_{k}(\ell)) \simeq k^{\times} / k^{\times \ell} \rightarrow (k^{h, \ell} )^{\times} / (k^{h, \ell} )^{\times \ell} \simeq \Hrm^{1}(G_{k^{h, \ell}}(\ell)) \simeq \Hrm^{1}(D_{w})
\end{equation}
is surjective. Similarly, density of $k^{\times \ell}$ in  $(k^{h,\ell})^{\times\ \ell}$ and continuity of $\overline{q}$ give
\[
k^\times \cap (k^{h,\ell})^{\times \ell} \subseteq \ker(\overline{q}), 
\]
so that $\overline{\pi}$ factors uniquely through a linear map $\widetilde{\pi} \colon \Hrm^1(G_{k^{h,\ell}}(\ell)) \rightarrow I^{1}$.

We claim $\widetilde{\pi}$ extends to a surjective map of algebras making the diagram 
\[
\begin{tikzcd}
	{\Hrm^{\ast}(G_{k}(\ell))} && {\Hrm^{\ast}(G_{k^{h, \ell}}(\ell))} \\
	& {\Hrm^{\ast}(G_{k}(\ell))/\phi(J) \simeq (\fieldl \oplus I)}
	\arrow["{\mathrm{res}}"', from=1-1, to=1-3]
	\arrow[from=1-1, to=2-2]
	\arrow[from=1-3, to=2-2]
\end{tikzcd}
\]
commute. By Bloch-Kato, this is equivalent to an equality
\[
\widetilde{\pi}([a]) \cup \widetilde{\pi}([1-a]) = 0
\]
inside $I^{2}$ for every $a \in k^{h, \ell} \setminus \{0,1\}$. By another application of density, we can write
\[
([a], [1-a]) = (\mathrm{res}([\tilde{a}]), \res([1-\tilde{a}]))
\]
for some $\tilde{a} \in k \setminus \{0, 1\}$, hence the needed relation follows as it holds in $\Hrm^{\ast}(G_{k}(\ell))$. Since $\dim_{\fieldl}(I^{1}) \geq 2$ and $I$ is indecomposable by assumption, we must have $I^{2} \neq 0$ as otherwise we would be able to split it as a direct sum of square-zero lines. We thus deduce that $\Hrm^{2}(G_{k^{h, \ell}}(\ell)) \neq 0$ as well. 

We now claim that $w(\ell) > 0$. To see this, suppose by contradiction that $w(\ell) = 0$. If that's the case, then the restriction to $\Hrm^{\ast}(G_{k^{h, \ell}}(\ell))$ annihilates symbols of principal units by \cref{lemma:description_of_restriction_in_cohomology_to_decomposition_group_associated_to_a_valuation_of_residue_characteristic_not_l}, and hence so does $\overline{\pi} \colon \Hrm^{1}(G_{k}(\ell)) \rightarrow I^{1}$, so $\overline{q}$ annihilates principal units. It follows that the composite valuation $w \circ u$ is a $q$-compatible refinement of $u$, contradicting maximality. 

Since (\ref{equation:surjective_map_from_h1_of_residue_field_to_the_residue_decomposition_group_in_proof_of_non_triviality_of_the_inertia}) is surjective, $G_{k^{h, \ell}}(\ell)$ is a finitely generated pro-$\ell$ group, which is not free as $\Hrm^{2}(G_{k^{h, \ell}}(\ell)) \neq 0$.  It follows that $k^{h, \ell}$, with the valuation extending $w$, satisfies the conditions of \cref{theorem:conditions_detecting_finite_extensions_of_ql_zeta_l}. Indeed, its valuation is rank one as the valuation group is the same as that of $k$, and it contains a primitive $\ell$-th root of unity since $K$ does and $u(\ell) = 0$. We thus have that:
\begin{enumerate}
    \item $G_{k^{h, \ell}}(\ell)$ is a Demu\v{s}kin group, in particular $\dim(\Hrm^{2}(G_{k^{h, \ell}}(\ell))) = 1$, 
    \item the residue field of $k^{h, \ell}$, and hence of $k$, is finite. 
\end{enumerate}
Since the map $\Hrm^{2}(G_{k^{h, \ell}}(\ell)) \rightarrow I^{2}$ is surjective, it is also injective by the first property, and hence so must be $\Hrm^{1}(G_{k^{h, \ell}}(\ell)) \rightarrow I^{1}$ by the perfectness of the cup product pairing in Demu\v{s}kin groups. As both sides are quadratic, we deduce that 
\begin{equation}
\label{equation:cohomology_of_the_ell_henselization_of_the_residue_field_realizes_the_ideal_i}
\Hrm^{\ast}(G_{k^{h, \ell}}(\ell)) \simeq (\fieldl \oplus I) \simeq \Hrm^{\ast}(G_{k}(\ell))/\phi(J). 
\end{equation}

Finally, we again consider the composite valuation $v \colonequals w \circ u$. Since $I_{u} \subseteq D_{u}$ is trivial by assumption, the decomposition group of the composite valuation is given by 
\[
D_{v} = D_{w} \subseteq G_{k}(\ell) \simeq D_{u} \subseteq G_{K}(\ell). 
\]
The inertia group $I_{v} \subseteq D_{v}$ must be non-trivial as the residue field of the composite valuation, which we can identify with the residue field of $k$, is finite and hence has a procyclic Galois group, contradicting that $D_{v}$ is Demu\v{s}kin. Since 
\[
D_{v} = D_{w} \simeq G_{k^{h, \ell}}(\ell),
\]
the isomorphism of (\ref{equation:cohomology_of_the_ell_henselization_of_the_residue_field_realizes_the_ideal_i}) shows that $D_{v}$ realizes $I$, ending the argument. 

The last part is an observation that $q$-compatible valuations exist, since the trivial valuation has this property. 
\end{proof}

We finish this paper with the proof of the main theorem, the Elementary Type Conjecture in its arithmetic form. For the convenience of the reader, and to set up notation, we restate the result: 

\begin{theorem}
\label{theorem:end_of_paper_elementary_type_conjecture_arithmetic_form}
Let $K$ be a field of characteristic $\mathrm{char}(K) \neq \ell$ and such that $\zeta_{\ell} \in K$. Suppose that $G_{K}(\ell)$ is finitely generated and let 
\[
\Hrm^{\ast}(G_{K}, \fieldl)_{+} \simeq \Hrm^{\ast}(G_{K}(\ell), \fieldl)_{+} \simeq I_{1} \oplus \ldots \oplus I_{n} 
\]
be a decomposition of the augmentation ideal into indecomposable ideals. Then for each $1 \leq i \leq n$, $I_{i}$ is realizable by a subgroup $G_{i} \subseteq G_{K}(\ell)$ satisfying
\begin{enumerate}
    \item if $\dim(I_{i}^{1}) = 1$ and $\dim(I_{i}^{2}) = 0$, then $G_{i} \simeq \ZZ_{\ell}$, 
    \item if $\dim(I_{i}^{1}) = 1$ and $\dim(I_{i}^{2}) \neq 0$, then $\ell = 2$ and $G_{i} \simeq C_{2}$, 
    \item if $\dim(I_{i}^{1}) \geq 2$, then $G_{i}$ is a decomposition subgroup of a valuation on $K$ extending to $K(\ell)$ with a non-trivial inertia subgroup. 
\end{enumerate}
For any choice of such realizing subgroups, the induced map 
\[
G_{1} \ast \ldots \ast G_{n} \rightarrow G_{K}(\ell)
\]
from the free pro-$\ell$ product is an isomorphism of pro-$\ell$ groups. 
\end{theorem}

\begin{proof}
The second part follows from the first, as the latter guarantees that the induced map 
\[
\Hrm^{\ast}(G_{K}(\ell)) \rightarrow \Hrm^{\ast}(G_{1} \ast \ldots \ast G_{n})
\]
is an isomorphism, and $\fieldl$-cohomology detects isomorphisms of pro-$\ell$ groups by Serre's criterion \cite[Chapter~I, \S4.2]{serre1997galois}. 

In \emph{(1)}, choose an element $g \in G_K(\ell)$ detected by a non-zero class $x \in I_i^1$ and annihilated by the complementary summands. By Becker's theorem \cite{becker1974euklidische} (that is, Artin-Schreier for finite subgroups of $G_{K}(\ell)$) and the fact that $x \cup x = 0$, the closed subgroup generated by $g$ is isomorphic to $\ZZ_\ell$ and realizes $I_i$.

In \emph{(2)}, we use an argument due to Efrat \cite[Corollary~4.2]{efrat2006quotients}, which we recall here for the convenience of the reader. Note that if $I_{i}^{2} \neq 0$, then graded-commutativity shows that necessarily $\ell = 2$. The Kummer symbol followed by the projection gives a map 
\begin{equation}
\label{equation:tate_argument_composite_of_kummer_symbol_and_q}
\begin{tikzcd}
	{K^{\times}} & {\Hrm^{1}(G_{K}(\ell), \fieldl)} & {I_{i}^{1} \simeq  \mathbf{F}_{2}}
	\arrow["{[-]}", from=1-1, to=1-2]
	\arrow["\pi", from=1-2, to=1-3]
	\arrow["q"', bend right=30, from=1-1, to=1-3]
\end{tikzcd}
\end{equation}
If $x \in I_{i}^{1}$ is non-zero, then $x^{2} = x \cup [-1] \neq 0$ by assumption, so that $q(-1) = 1$. Moreover, $q(a)q(1-a) = 0$ by the Steinberg relation. Thus, by the ordering criterion of Bass--Tate
\cite[I, Theorem~3.1]{bass1973k}, the kernel of $q$ is the positive cone of an ordering on $K$. The needed subgroup $G_{i}$ is the image of the absolute Galois group of a real closure of $K$ for this ordering under the quotient map $G_{K} \rightarrow G_{K}(2)$. 

The case $(3)$ is exactly \cref{proposition:realization_by_decomposition_groups_of_refinements_of_a_maximal_compatible_valuation}. 
\end{proof}

\providecommand{\bysame}{\leavevmode\hbox to3em{\hrulefill}\thinspace}
\providecommand{\MR}{\relax\ifhmode\unskip\space\fi MR }
\providecommand{\MRhref}[2]{%
  \href{http://www.ams.org/mathscinet-getitem?mr=#1}{#2}
}
\providecommand{\href}[2]{#2}

\end{document}